\documentclass[10pt,reqno]{amsart}

\usepackage{amssymb}
\usepackage{microtype}
\usepackage{enumitem}
\usepackage[hidelinks]{hyperref}

\usepackage{orcidlink}

\newcommand{\orcidid}[1]{%
	\orcidlink{#1}\,\href{https://orcid.org/#1}{\texttt{#1}}}

\hypersetup{
  pdftitle={A level-set approach to Pietsch domination},
  pdfauthor={Nacib G. Albuquerque, Anselmo Raposo Jr., Joedson Santos},
  pdfsubject={Pietsch domination for upper semicontinuous kernels},
  pdfkeywords={Pietsch domination, absolutely summing operators,
    upper semicontinuity, level sets}
}

\theoremstyle{plain}
\newtheorem{theorem}{Theorem}[section]
\newtheorem{proposition}[theorem]{Proposition}
\newtheorem{corollary}[theorem]{Corollary}
\newtheorem{lemma}[theorem]{Lemma}

\theoremstyle{definition}
\newtheorem{example}[theorem]{Example}

\theoremstyle{remark}
\newtheorem{remark}[theorem]{Remark}

\newcommand{\N}{\mathbb N}
\newcommand{\Pcal}{\mathcal P}
\newcommand{\Hcal}{\mathcal H}
\newcommand{\Lcal}{\mathcal L}
\newcommand{\one}{\mathbf 1}

\numberwithin{equation}{section}

\begin{document}

\title[Level-set approach to Pietsch domination]
{A level-set approach to Pietsch domination}

\author[Albuquerque]{N.~G.~Albuquerque$^{\dagger}$}
\address[N.~G.~Albuquerque]{Departamento de Matem\'atica \newline\indent
Universidade Federal da Para\'iba \newline\indent
Jo\~ao Pessoa - PB \newline\indent
58.051-900 (Brazil) \newline\indent
{\normalfont ORCID~\orcidid{0000-0002-4775-354X}}}
\email{\href{mailto:ngalbuquerque@mat.ufpb.br}{ngalbuquerque@mat.ufpb.br}}
\thanks{$^{\dagger}$\,Corresponding author. E-mail:
\href{mailto:ngalbuquerque@mat.ufpb.br}{\texttt{ngalbuquerque@mat.ufpb.br}}}

\author[Raposo Jr.]{A.~Raposo Jr.}
\address[A.~Raposo Jr.]{Coordena\c{c}\~ao do Curso de Matem\'atica -- Bacharelado \newline\indent
Universidade Federal do Maranh\~ao \newline\indent
S\~ao Lu\'is - MA \newline\indent
65.080-805 (Brazil) \newline\indent
{\normalfont ORCID~\orcidid{0000-0001-7930-1778}}}
\email{\href{mailto:anselmo.junior@ufma.br}{anselmo.junior@ufma.br}}

\author[Santos]{J.~Santos}
\address[J.~Santos]{Departamento de Matem\'atica \newline\indent
Universidade Federal da Para\'iba \newline\indent
Jo\~ao Pessoa - PB \newline\indent
58.051-900 (Brazil) \newline\indent
{\normalfont ORCID~\orcidid{0000-0002-1646-1878}}}
\email{\href{mailto:joedson.santos@academico.ufpb.br}{joedson.santos@academico.ufpb.br}}

\subjclass[2020]{Primary 47B10; Secondary 47L20}

\keywords{Pietsch domination theorem, absolutely summing operators, upper semicontinuity, level sets, dyadic discretization}

\begin{abstract}
We show that the continuity assumption in the abstract Pietsch
domination theorem can be replaced by upper semicontinuity in the
compact variable, without changing the optimal constant. For weighted indicators of closed sets, the theorem relates
finite overlap estimates to lower bounds on the measures of the sets.
We also relate this viewpoint to the classical
Pietsch integral through a level-set representation and study a
discontinuous dyadic kernel whose associated summing constant is
equivalent to $\pi_p(T)$. For the identity on every finite-dimensional
real or complex Hilbert space of dimension at least two, we show that
the optimal dyadic constant is strictly smaller than the classical
$p$-summing constant for every $p>0$. We compute both constants
explicitly on $\mathbb R^3$ and $\mathbb C^2$.
\end{abstract}

\maketitle

\section{Introduction}

Let $X$ and $Y$ be Banach spaces and let $0<p<\infty$. The classical
Pietsch domination theorem states that an operator
$T\in\Lcal(X;Y)$ is absolutely $p$-summing if and only if there exist
a constant $C\geq 0$ and a regular Borel probability measure $\mu$
on the weak-star compact set $B_{X^*}$ such that
\begin{equation}\label{eq:classical-pietsch-intro}
\|Tx\|\leq C
\left(
\int_{B_{X^*}} |x^*(x)|^p\,d\mu(x^*)
\right)^{1/p}
\qquad (x\in X).
\end{equation}
The least possible constant is $\pi_p(T)$; see \cite{DJT,Pietsch}.

An abstract form of this result was obtained in \cite{BPR}, and a more general version was proved in \cite{PSgeneral}; see also \cite{PSS}. These formulations have been used, for instance, in nonlinear extrapolation \cite{BPSS}, in the study of Cohen strongly summing operators \cite{Campos}, and for summing classes determined by sequence spaces \cite{BotelhoSantos}.

The usefulness of the abstract formulation can also be seen in papers by other authors. Saadi observed that the domination theorem for Lipschitz strongly $p$-summing operators is a direct instance of the unified Pietsch domination theorem \cite{Saadi}. Cabrera-Padilla, Jim\'enez-Vargas and Ruiz-Casternado obtained the Pietsch domination theorem for $p$-summing Bloch mappings by identifying these maps as $R$--$S$ abstract $p$-summing and applying the general theorem \cite{CabreraJimenezRuiz}. The unified theorem is also cited in the work of Masty\l{}o and S\'anchez P\'erez on Lipschitz $(q,p)$-summing maps from $C(K)$-spaces, where integral domination estimates are proved \cite{MastyloSanchez}. These results illustrate the scope of the continuous abstract framework. The question considered here concerns its kernel hypothesis: can continuity in the compact variable be weakened while retaining domination with the optimal finite-sum constant?

In \cite{PSgeneral}, the section
\[
 \varphi\longmapsto R(\varphi,x,b)
\]
is assumed to be continuous on a compact Hausdorff space.
We show that upper semicontinuity suffices to obtain a single
dominating measure with the optimal finite-sum constant. We give a
direct proof using Ky Fan's lemma and explain how the result also follows
from the continuous theorem by considering all continuous majorants
simultaneously (Remark~\ref{rem:majorants}).

This weakening is useful for kernels defined by closed level sets. For $x\neq0$ and $0<t\leq1$, put
\begin{equation}\label{eq:Nt-intro}
 N_t(x)=\big\{x^*\in B_{X^*}:|x^*(x)|\geq t\|x\|\big\}.
\end{equation}
The set $N_t(x)$ is weak-star closed, so its indicator is upper semicontinuous, but in general it is not continuous. Moreover, Cavalieri's formula gives
\begin{equation}\label{eq:layer-cake-intro}
 \int_{B_{X^*}}|x^*(x)|^p\,d\mu(x^*)
 =p\|x\|^p\int_0^1 t^{p-1}\mu\big(N_t(x)\big)\,dt.
\end{equation}
Thus the usual Pietsch integral can be written entirely in terms of closed upper levels.
The distinction between integrating over all levels and retaining
only selected levels is essential here. In \eqref{eq:layer-cake-intro},
changing $\geq$ to $>$ has no effect on the integral in $t$. At a
prescribed level, however, the boundary may have positive measure.
For instance, if $\mu=\delta_{x^*}$ and $|x^*(x)|=t\|x\|$, the closed
level has measure one and the strict level has measure zero.

Keeping the closed levels at the dyadic thresholds leads to
the discontinuous function
\[
 \phi(t)=\sum_{k=1}^{\infty}2^{-k}\one_{[2^{-k},1]}(t),
 \qquad 0\leq t\leq1.
\]
Since $t\leq\phi(t)\leq2t$, the corresponding finite-sum inequality is equivalent to absolute $p$-summability, with an associated constant $\pi_{p,\phi}(T)$ satisfying $\frac12\pi_p(T)\leq\pi_{p,\phi}(T)\leq\pi_p(T)$. Applying the upper semicontinuous domination theorem to this discontinuous dyadic kernel gives a probability measure for which the domination holds with the exact optimal constant $\pi_{p,\phi}(T)$:
\[
 \|Tx\|\leq \pi_{p,\phi}(T)\|x\|
 \left[(2^p-1)\sum_{k=1}^{\infty}2^{-kp}
 \mu\big(N_{2^{-k}}(x)\big)\right]^{1/p}.
\]

Classical Pietsch domination and $t\leq\phi(t)$ already yield
this estimate with $\pi_p(T)$ in place of $\pi_{p,\phi}(T)$. Can the
optimal dyadic constant be strictly smaller? For the identity $I$ on
Euclidean three-space, we obtain
\[
  \pi_{p,\phi}(I)=(2-2^{-p})^{1/p}
  < (p+1)^{1/p}=\pi_p(I)
  \qquad(0<p<\infty).
\]
More generally, $\pi_{p,\phi}(I_H)<\pi_p(I_H)$ for every finite-dimensional
real or complex Hilbert space $H$ of dimension at least two. The invariant
probability measure on the unit sphere is optimal for both kernels
(Proposition~\ref{prop:spherical} and Example~\ref{ex:strict-dyadic}).

Section~2 contains the abstract theorem. Section~3 treats closed sets and the classical Pietsch integral. Section~4 treats dyadic domination and computes the constants for Hilbert space identities.

\section{An abstract domination theorem}

Let $E$ and $G$ be nonempty sets, let $K$ be a nonempty compact Hausdorff space, let $\Hcal$ be a nonempty family, and consider mappings
\[
 R:K\times E\times G\longrightarrow [0,\infty),
 \qquad
 S:\Hcal\times E\times G\longrightarrow [0,\infty).
\]
We emphasize that no algebraic structure on $E$, $G$, or $\Hcal$ is required in the present framework. Although $G$ is assumed to be a Banach space in \cite{PSgeneral}, the part of the argument from that paper that is used below, namely, the passage to the weighted finite-sum inequality, does not require any algebraic or topological structure on $G$. Consequently, here $G$ may be taken to be an arbitrary nonempty set.

For $0<p<\infty$, an element $f\in\Hcal$ is said to be \emph{$R$--$S$ abstract $p$-summing} if there is a constant $C\geq0$ such that
\begin{equation}\label{eq:abstract-summing}
 \left(\sum_{j=1}^{m}S(f,x_j,b_j)^p\right)^{1/p}
 \leq C\sup_{\varphi\in K}
 \left(\sum_{j=1}^{m}R(\varphi,x_j,b_j)^p\right)^{1/p}
\end{equation}
for every $m\in\N$, $x_1,\ldots,x_m\in E$, and $b_1,\ldots,b_m\in G$. We denote by $\pi_{R,S,p}(f)$ the infimum of the constants $C$ for which \eqref{eq:abstract-summing} holds.

We shall use the following weighted form of \eqref{eq:abstract-summing}. Its proof is the repetition argument used in \cite[Section~3]{PSgeneral}, attributed there to M. Mendel and G. Schechtman. Importantly, although \cite{PSgeneral} is formulated with $G$ a Banach space, this particular argument does not use scalar multiplication or any other algebraic operation on the elements of $G$. If \eqref{eq:abstract-summing} holds with constant $C$, then
\begin{equation}\label{eq:weighted}
 \sum_{j=1}^{m}\lambda_jS(f,x_j,b_j)^p
 \leq C^p\sup_{\varphi\in K}
 \sum_{j=1}^{m}\lambda_jR(\varphi,x_j,b_j)^p
\end{equation}
for every choice of nonnegative scalars $\lambda_1,\ldots,\lambda_m$. Indeed, integer weights are obtained by repeating each pair $(x_j,b_j)$ the prescribed number of times in \eqref{eq:abstract-summing}, then rational weights follow by clearing denominators, and arbitrary nonnegative weights follow by approximation. In particular, the weights act only on the numerical terms in the inequality and are never absorbed into the elements $b_j$. This justifies the weighted inequality in the present setting where $G$ is merely a nonempty set.

A real-valued upper semicontinuous function on a compact space is bounded above and attains its maximum. In our applications the relevant functions are nonnegative, and hence they are bounded. We shall also use the following fact.

\begin{lemma}\label{lem:integral-usc}
Let $K$ be a nonempty compact Hausdorff space and let $h:K\to\mathbb R$ be bounded and upper semicontinuous. Then
\begin{equation}\label{eq:integral-usc}
 \Phi_h:\Pcal(K)\longrightarrow\mathbb R,\qquad
 \Phi_h(\mu)=\int_K h\,d\mu,
\end{equation}
is upper semicontinuous for the weak-star topology on the compact convex set $\Pcal(K)$ of regular Borel probability measures on $K$.
\end{lemma}

\begin{proof}
Fix $\mu_0\in\Pcal(K)$ and $\varepsilon>0$. We first construct a continuous majorant of $h$ that is close to $h$ in $L_1(\mu_0)$. Choose real numbers $A\leq h\leq B$, a number $0<\delta<\varepsilon/2$, and $N\in\mathbb N$ such that $B\leq A+N\delta$. For $1\leq j\leq N$, the set
\[
 F_j=\{x\in K:h(x)\geq A+j\delta\}
\]
is closed. By regularity of $\mu_0$, choose an open set $U_j\supset F_j$ such that
\[
 \mu_0(U_j\setminus F_j)<\frac{\varepsilon}{2N\delta}.
\]
Since a compact Hausdorff space is normal, Urysohn's lemma gives $\varphi_j\in C(K)$ with $0\leq\varphi_j\leq1$, $\varphi_j=1$ on $F_j$, and $\varphi_j=0$ on $K\setminus U_j$. Put
\[
 f=A+\delta+\delta\sum_{j=1}^N\varphi_j.
\]
Then $f\in C(K)$ and $f\geq h$. Indeed, the corresponding step function
\[
 s=A+\delta+\delta\sum_{j=1}^N\one_{F_j}
\]
satisfies $h\leq s\leq h+\delta$, while $f\geq s$. Moreover,
\[
 \int_K(f-h)\,d\mu_0
 \leq\delta+\delta\sum_{j=1}^N\mu_0(U_j\setminus F_j)
 <\varepsilon.
\]
Since $\mu\mapsto\int_K f\,d\mu$ is weak-star continuous, there is a neighborhood $U$ of $\mu_0$ such that
\[
 \int_K f\,d\mu<\int_K f\,d\mu_0+\varepsilon
 \qquad(\mu\in U).
\]
Therefore, for every $\mu\in U$,
\[
 \int_K h\,d\mu\leq\int_K f\,d\mu
 <\int_K h\,d\mu_0+2\varepsilon.
\]
Thus $\Phi_h$ is upper semicontinuous at $\mu_0$.
\end{proof}

We combine Lemma~\ref{lem:integral-usc} with Ky Fan's lemma in the form stated in \cite[Lemma~4.3]{PSS}.

\begin{theorem}\label{thm:usc-pietsch}
Assume that, for every $x\in E$ and $b\in G$, the function
\[
 R_{x,b}:K\longrightarrow[0,\infty),\qquad
 R_{x,b}(\varphi)=R(\varphi,x,b),
\]
is upper semicontinuous. Let $0<p<\infty$ and $f\in\Hcal$. Then the following assertions are equivalent:

\begin{enumerate}[label=\textup{(\roman*)}]
\item $f$ is $R$--$S$ abstract $p$-summing.
\item There exist a constant $C\geq0$ and a regular Borel probability measure $\mu$ on $K$ such that
\begin{equation}\label{eq:usc-domination}
 S(f,x,b)\leq C\left(\int_K R(\varphi,x,b)^p\,d\mu(\varphi)\right)^{1/p}
\end{equation}
for every $x\in E$ and $b\in G$.
\end{enumerate}
Moreover, the least possible constant in \eqref{eq:usc-domination} is $\pi_{R,S,p}(f)$.
\end{theorem}

\begin{proof}
Assume first that \eqref{eq:usc-domination} holds. Summing the $p$th powers for finitely many pairs $(x_j,b_j)$ and using that $\mu$ is a probability measure, we obtain
\begin{align*}
 \sum_{j=1}^{m}S(f,x_j,b_j)^p
 &\leq C^p\int_K\sum_{j=1}^{m}R(\varphi,x_j,b_j)^p\,d\mu(\varphi)\\
 &\leq C^p\sup_{\varphi\in K}\sum_{j=1}^{m}R(\varphi,x_j,b_j)^p.
\end{align*}
Thus $f$ is $R$--$S$ abstract $p$-summing and $\pi_{R,S,p}(f)\leq C$.

Conversely, suppose that \eqref{eq:abstract-summing} holds with constant $C$. For every finite family $x_1,\ldots,x_m\in E$, $b_1,\ldots,b_m\in G$, and nonnegative weights $\lambda_1,\ldots,\lambda_m$, define
\[
 g(\mu)=\sum_{j=1}^{m}\lambda_jS(f,x_j,b_j)^p
 -C^p\int_K\sum_{j=1}^{m}\lambda_jR(\varphi,x_j,b_j)^p\,d\mu(\varphi),
 \qquad \mu\in\Pcal(K).
\]
Let $\mathcal F$ be the family of all such functions. Since $t\mapsto t^p$ is continuous and increasing on $[0,\infty)$, the integrand is upper semicontinuous and bounded. By Lemma~\ref{lem:integral-usc}, every $g\in\mathcal F$ is lower semicontinuous. It is also affine, hence convex, on $\Pcal(K)$.

The family $\mathcal F$ is concave in the sense required by Ky Fan's lemma. Indeed, a convex combination of two members of $\mathcal F$ is obtained by concatenating their finite families and multiplying the corresponding weights by the coefficients of the convex combination.

Fix $g\in\mathcal F$. The upper semicontinuous function
\[
 \varphi\longmapsto \sum_{j=1}^{m}\lambda_jR(\varphi,x_j,b_j)^p
\]
attains its maximum at some $\varphi_g\in K$. Let $\delta_{\varphi_g}$ be the Dirac measure at $\varphi_g$. The weighted form \eqref{eq:weighted} gives
\[
 g(\delta_{\varphi_g})
 =\sum_{j=1}^{m}\lambda_jS(f,x_j,b_j)^p
 -C^p\sup_{\varphi\in K}\sum_{j=1}^{m}\lambda_jR(\varphi,x_j,b_j)^p
 \leq0.
\]
Ky Fan's lemma now yields a measure $\mu\in\Pcal(K)$ such that $g(\mu)\leq0$ for every $g\in\mathcal F$. Choosing $m=1$ and $\lambda_1=1$ gives
\[
 S(f,x,b)^p\leq C^p\int_K R(\varphi,x,b)^p\,d\mu(\varphi),
\]
which is \eqref{eq:usc-domination}.

Finally, the argument works with every admissible summing constant $C$. If $C_n\downarrow\pi_{R,S,p}(f)$ is a sequence of admissible constants, then passing to the limit in \eqref{eq:abstract-summing} shows that $\pi_{R,S,p}(f)$ itself is admissible. We may therefore take $C=\pi_{R,S,p}(f)$ in the preceding argument. Together with the first implication, this proves the equality of the optimal constants.
\end{proof}

\begin{remark}\label{rem:several-kernels}
The same argument applies to \cite[Theorem~4.6]{PSS}. In its proof, continuity of the sections of the kernels is used only to obtain maxima on the compact sets and lower semicontinuity of the Ky Fan functions. Both properties remain valid for upper semicontinuous sections. Hence the several-kernel version of the theorem also holds under this weaker assumption.
\end{remark}

\begin{remark}\label{rem:strict}
The extension from continuity to upper semicontinuity is strict. If $F$ is a proper closed, nonopen subset of $K$, then $\one_F$ is upper semicontinuous and discontinuous. Thus Theorem~\ref{thm:usc-pietsch} applies directly to kernels that do not satisfy the hypotheses of the continuous versions in \cite{BPR,PSgeneral}.
\end{remark}

\begin{remark}[Simultaneous continuous majorants]\label{rem:majorants}
There is a short reduction of Theorem~\ref{thm:usc-pietsch} to the
continuous case. Suppose that \eqref{eq:abstract-summing} holds with
constant $C>0$. Enlarge the index set to
\[
 \widetilde E=\{(x,b,h)\in E\times G\times C(K;\mathbb R):
                          h\geq R_{x,b}^{\,p}\}.
\]
With $\widetilde G=\{0\}$ and $z=(x,b,h)$, put
\[
 \widetilde R(\varphi,z,0)=h(\varphi),\qquad
 \widetilde S(f,z,0)=S(f,x,b)^p.
\]
Raising \eqref{eq:abstract-summing} to the $p$th power and replacing
each $R_{x_j,b_j}^{\,p}$ by any continuous majorant $h_j$ gives the
finite-sum inequality for these data with exponent $1$ and constant
$C^p$. Applying \cite[Theorem~3.1 and its proof]{PSgeneral} once to
this enlarged family gives a single $\mu\in\Pcal(K)$ such that
\[
 S(f,x,b)^p\leq C^p\int_K h\,d\mu
 \qquad ((x,b,h)\in\widetilde E).
\]
For fixed $(x,b)$, the approximation in the proof of
Lemma~\ref{lem:integral-usc} gives
\[
 \inf_{\substack{h\in C(K;\mathbb R)\\ h\geq R_{x,b}^{\,p}}}
      \int_K h\,d\mu=\int_K R_{x,b}^{\,p}\,d\mu.
\]
Taking this infimum with $\mu$ fixed yields \eqref{eq:usc-domination}
with the original constant. If $C=0$, then $S(f,\cdot,\cdot)=0$ and
any probability measure suffices.
\end{remark}

\smallskip
\noindent\textit{Formal verification.}
The companion Lean project~\cite{ASRLean} contains a formal proof of
Theorem~\ref{thm:usc-pietsch}, including attainment of the optimal
constant. The proof follows the reduction in Remark~\ref{rem:majorants}
and derives the continuous case from Hahn--Banach separation and the
Riesz--Markov--Kakutani representation theorem.

\section{Closed sets and classical Pietsch domination}

We first apply Theorem~\ref{thm:usc-pietsch} to indicators of closed sets.

\begin{theorem}\label{thm:closed-set}
Let $\Gamma:E\times G\to 2^K$ assign to each $(x,b)$ a closed subset $\Gamma(x,b)$ of $K$, and let $w:E\times G\to[0,\infty)$. For $f\in\Hcal$ and $0<p<\infty$, the following assertions are equivalent:

\begin{enumerate}[label=\textup{(\roman*)}]
\item There is $C\geq0$ such that
\begin{equation}\label{eq:closed-finite}
 \left(\sum_{j=1}^{m}S(f,x_j,b_j)^p\right)^{1/p}
 \leq C\sup_{\varphi\in K}
 \left(\sum_{j=1}^{m}w(x_j,b_j)^p
 \one_{\Gamma(x_j,b_j)}(\varphi)\right)^{1/p}
\end{equation}
for all finite families $(x_j,b_j)$.
\item There exist $C\geq0$ and $\mu\in\Pcal(K)$ such that
\begin{equation}\label{eq:closed-measure}
 S(f,x,b)\leq Cw(x,b)\mu\big(\Gamma(x,b)\big)^{1/p}
\end{equation}
for every $(x,b)\in E\times G$.
\end{enumerate}
The optimal constants in \eqref{eq:closed-finite} and \eqref{eq:closed-measure} coincide.
\end{theorem}

\begin{proof}
Set
\[
 R(\varphi,x,b)=w(x,b)\one_{\Gamma(x,b)}(\varphi).
\]
Because $\Gamma(x,b)$ is closed, $\one_{\Gamma(x,b)}$ is upper semicontinuous. The result follows from Theorem~\ref{thm:usc-pietsch}.
\end{proof}

\begin{remark}
The supremum in \eqref{eq:closed-finite} measures the maximal weighted overlap of the sets $\Gamma(x_j,b_j)$.
\end{remark}

\subsection{The classical Pietsch integral}

Let $(\Omega,\Sigma,\nu)$ be a $\sigma$-finite measure space and let $u:\Omega\to[0,\infty]$ be measurable. For $0<p<\infty$, Tonelli's theorem gives
\begin{equation}\label{eq:general-cavalieri}
 \int_\Omega u(\omega)^p\,d\nu(\omega)
 =p\int_0^\infty t^{p-1}
 \nu\big(\{\omega\in\Omega:u(\omega)\geq t\}\big)\,dt.
\end{equation}
Indeed, this follows by integrating the pointwise identity
\[
 u(\omega)^p=p\int_0^\infty t^{p-1}
 \one_{\{u(\omega)\geq t\}}\,dt.
\]

\begin{proposition}\label{prop:layer-cake}
Let $X$ and $Y$ be Banach spaces, let $0<p<\infty$, and let $\mu$ be a regular Borel probability measure on $B_{X^*}$. For $x\in X\setminus\{0\}$ and $0<t\leq1$, put
\[
 N_t(x)=\big\{x^*\in B_{X^*}:|x^*(x)|\geq t\|x\|\big\},
\]
and set $N_t(0)=B_{X^*}$. Then, for every $x\in X$,
\begin{equation}\label{eq:layer-cake}
 \int_{B_{X^*}}|x^*(x)|^p\,d\mu(x^*)
 =p\|x\|^p\int_0^1 t^{p-1}\mu\big(N_t(x)\big)\,dt.
\end{equation}
Consequently, an operator $T\in\Lcal(X;Y)$ is absolutely $p$-summing if and only if there exist $C\geq0$ and $\mu\in\Pcal(B_{X^*})$ such that
\begin{equation}\label{eq:classical-level-set-dom}
 \|Tx\|\leq C\|x\|
 \left[p\int_0^1t^{p-1}\mu\big(N_t(x)\big)\,dt\right]^{1/p}
\end{equation}
for every $x\in X$. The least possible constant in \eqref{eq:classical-level-set-dom} is $\pi_p(T)$.
\end{proposition}

\begin{proof}
For $x=0$, both sides of \eqref{eq:layer-cake} are zero. Let $x\neq0$ and define
\[
 Z_x:B_{X^*}\longrightarrow[0,1],
 \qquad
 Z_x(x^*)=\frac{|x^*(x)|}{\|x\|}.
\]
The range is contained in $[0,1]$ because $|x^*(x)|\leq\|x^*\|\,\|x\|\leq\|x\|$. Moreover,
\[
 \{x^*\in B_{X^*}:Z_x(x^*)\geq t\}=N_t(x).
\]
Apply \eqref{eq:general-cavalieri} to the measurable function $Z_x$ on the probability space $(B_{X^*},\mu)$. Since $Z_x\leq1$, all upper level sets are empty for $t>1$, and therefore
\[
 \int_{B_{X^*}}Z_x(x^*)^p\,d\mu(x^*)
 =p\int_0^1t^{p-1}\mu\big(N_t(x)\big)\,dt.
\]
Multiplying by $\|x\|^p$ yields \eqref{eq:layer-cake}.

Now suppose that $T$ is absolutely $p$-summing. By the classical Pietsch domination theorem, there is a regular Borel probability measure $\mu$ such that
\[
 \|Tx\|\leq\pi_p(T)
 \left(\int_{B_{X^*}}|x^*(x)|^p\,d\mu(x^*)\right)^{1/p}.
\]
Substituting \eqref{eq:layer-cake} gives \eqref{eq:classical-level-set-dom} with $C=\pi_p(T)$. Conversely, \eqref{eq:classical-level-set-dom} and \eqref{eq:layer-cake} reproduce the usual Pietsch domination inequality, so $T$ is absolutely $p$-summing. Since the two domination inequalities are identical after substitution, their optimal constants also coincide.
\end{proof}

\begin{remark}\label{rem:one-vs-all-levels}
Formula \eqref{eq:layer-cake} uses all the levels $N_t(x)$, not a single fixed level. Since each $N_t(x)$ is weak-star closed, its indicator is upper semicontinuous. This provides a conceptual link between the classical Pietsch integral and the upper semicontinuous kernels treated in Theorem~\ref{thm:usc-pietsch}; the level-set representation itself follows directly from Cavalieri's formula and the classical Pietsch domination theorem.
\end{remark}

\section{A dyadic discretization}

Let $\psi:[0,1]\to[0,\infty)$ be nondecreasing, upper semicontinuous, and satisfy $\psi(0)=0$. For $x\neq0$ define
\begin{equation}\label{eq:gauge-kernel}
 R_\psi(x^*,x)=\|x\|\psi\left(\frac{|x^*(x)|}{\|x\|}\right),
 \qquad x^*\in B_{X^*},
\end{equation}
and set $R_\psi(x^*,0)=0$. Since $x^*\mapsto |x^*(x)|/\|x\|$ is weak-star continuous for $x\neq0$ and $\psi$ is upper semicontinuous, the composition $R_\psi(\cdot,x)$ is upper semicontinuous; the case $x=0$ is immediate.

For $T\in\Lcal(X;Y)$, let $\pi_{p,\psi}(T)$ denote the least constant $C$ for which
\begin{equation}\label{eq:psi-summing}
 \left(\sum_{j=1}^{m}\|Tx_j\|^p\right)^{1/p}
 \leq C\sup_{x^*\in B_{X^*}}
 \left(\sum_{j=1}^{m}R_\psi(x^*,x_j)^p\right)^{1/p}
\end{equation}
holds for every finite family $x_1,\ldots,x_m\in X$. We set $\pi_{p,\psi}(T)=\infty$ when no such constant exists. We use function symbols for the second index in order to distinguish this notation from the usual notation $\pi_{p,q}$ for absolutely $(p,q)$-summing operators.

\begin{proposition}\label{prop:gauge-comparison}
Let $T\in\Lcal(X;Y)$. Suppose there are constants $0<a\leq b<\infty$ such that
\begin{equation}\label{eq:gauge-comparable}
 at\leq\psi(t)\leq bt\qquad (0\leq t\leq1).
\end{equation}
Then $\pi_{p,\psi}(T)<\infty$ if and only if $T$ is absolutely $p$-summing, and
\begin{equation}\label{eq:norm-comparison}
 \frac1b\pi_p(T)\leq\pi_{p,\psi}(T)\leq\frac1a\pi_p(T).
\end{equation}
\end{proposition}

\begin{proof}
By \eqref{eq:gauge-comparable},
\[
 a|x^*(x)|\leq R_\psi(x^*,x)\leq b|x^*(x)|.
\]
The conclusion follows directly from the definitions of $\pi_p(T)$ and $\pi_{p,\psi}(T)$.
\end{proof}

We shall use functions of the following form. Let
$1\geq\theta_1\geq\theta_2\geq\cdots>0$ and let $(a_k)$ be a sequence of nonnegative numbers with $\sum_{k=1}^{\infty}a_k<\infty$. Define
\begin{equation}\label{eq:step-gauge}
 \psi(t)^p=\sum_{k=1}^{\infty}a_k\one_{[\theta_k,1]}(t).
\end{equation}
The series converges uniformly, so $\psi^p$ is upper semicontinuous. Since $s\mapsto s^{1/p}$ is continuous and increasing on $[0,\infty)$, $\psi=(\psi^p)^{1/p}$ is also upper semicontinuous; moreover, $\psi$ is nondecreasing and $\psi(0)=0$. If $\pi_{p,\psi}(T)<\infty$, apply Theorem~\ref{thm:usc-pietsch} with
\[
 K=B_{X^*},\qquad E=X,\qquad G=\{0\},\qquad\Hcal=\Lcal(X;Y),\qquad
 S(A,x,0)=\|Ax\|,
\]
and $R(x^*,x,0)=R_\psi(x^*,x)$, with $f=T$. There is a regular Borel probability measure $\mu$ on $B_{X^*}$ such that, by Tonelli's theorem,
\begin{equation}\label{eq:step-dom}
 \|Tx\|\leq C\|x\|
 \left(\sum_{k=1}^{\infty}a_k\mu(N_{\theta_k}(x))\right)^{1/p}.
\end{equation}
The constant may be chosen equal to $\pi_{p,\psi}(T)$.

Now define
\begin{equation}\label{eq:phi-def}
 \phi(t)=\sum_{k=1}^{\infty}2^{-k}\one_{[2^{-k},1]}(t),
 \qquad 0\leq t\leq1.
\end{equation}
The series converges uniformly, so $\phi$ is upper semicontinuous. If $0<t<1$ and $2^{-n}\leq t<2^{-(n-1)}$, then $\phi(t)=2^{-(n-1)}$. The endpoint values are $\phi(0)=0$ and $\phi(1)=1$. Hence
\begin{equation}\label{eq:phi-comparison}
 t\leq \phi(t)\leq2t\qquad(0\leq t\leq1).
\end{equation}
Moreover,
\begin{equation}\label{eq:phi-layer}
 \phi(t)^p=(2^p-1)\sum_{k=1}^{\infty}2^{-kp}\one_{[2^{-k},1]}(t).
\end{equation}
Indeed, on the interval $2^{-n}\leq t<2^{-(n-1)}$, the right-hand side is the geometric sum
\[
 (2^p-1)\sum_{k=n}^{\infty}2^{-kp}
 =2^{-(n-1)p}=\phi(t)^p.
\]
The endpoints are clear.

\begin{corollary}\label{cor:dyadic}
Let $X,Y$ be Banach spaces, let $0<p<\infty$, and let $T\in\Lcal(X;Y)$. Then $\pi_{p,\phi}(T)<\infty$ if and only if $T$ is absolutely $p$-summing. Moreover,
\begin{equation}\label{eq:phi-norm}
 \frac12\pi_p(T)\leq\pi_{p,\phi}(T)\leq\pi_p(T).
\end{equation}
If $T$ is absolutely $p$-summing, there is a regular Borel probability measure $\mu$ on $B_{X^*}$ such that
\begin{equation}\label{eq:dyadic-dom}
 \|Tx\|\leq \pi_{p,\phi}(T)\|x\|
 \left[(2^p-1)\sum_{k=1}^{\infty}2^{-kp}
 \mu\big(N_{2^{-k}}(x)\big)\right]^{1/p}
\end{equation}
for all $x\in X$. The constant $\pi_{p,\phi}(T)$ is the least possible constant in this inequality, when the measure is allowed to vary.
\end{corollary}

\begin{proof}
The first assertion and \eqref{eq:phi-norm} follow from Proposition~\ref{prop:gauge-comparison} and \eqref{eq:phi-comparison}. For an absolutely $p$-summing operator $T$, apply Theorem~\ref{thm:usc-pietsch} with $K=B_{X^*}$, $E=X$, $G=\{0\}$, $\Hcal=\Lcal(X;Y)$, $S(A,x,0)=\|Ax\|$, $R(x^*,x,0)=R_\phi(x^*,x)$, and $f=T$. Formula \eqref{eq:phi-layer} and monotone convergence give
\begin{align*}
 \int_{B_{X^*}}R_\phi(x^*,x)^p\,d\mu(x^*)
 &=\|x\|^p(2^p-1)\sum_{k=1}^{\infty}2^{-kp}
 \mu(N_{2^{-k}}(x)),
\end{align*}
which yields \eqref{eq:dyadic-dom}. Conversely, any constant $C$ admissible in the same domination inequality gives \eqref{eq:psi-summing} with $\psi=\phi$ by summing $p$th powers and integrating. Hence $\pi_{p,\phi}(T)\leq C$, proving optimality.
\end{proof}

\subsection{A strict improvement on Hilbert spaces}

The upper estimate in \eqref{eq:phi-norm} is an equality for every
rank-one operator $T$. Indeed, $\phi\leq 1$ gives
$\|T\|\leq\pi_{p,\phi}(T)$ by taking $m=1$ in \eqref{eq:psi-summing},
and writing $Tx=x^*(x)y$ gives $\pi_p(T)=\|T\|$.
For Hilbert space identities the situation changes as soon as the
dimension exceeds one.

\begin{proposition}[Spherical averaging]\label{prop:spherical}
Let $H$ be a real or complex Hilbert space of finite dimension at least
two, and let $\sigma$ be the rotation-invariant probability measure on
its unit sphere $S_H$. Fix $e\in S_H$ and $0<p<\infty$. For any
nondecreasing upper semicontinuous $\psi:[0,1]\to[0,\infty)$ with
$\psi(0)=0$, put
\[
 M_{p,\psi}=\int_{S_H}\psi(|\langle u,e\rangle|)^p\,d\sigma(u).
\]
Then $\pi_{p,\psi}(I_H)=M_{p,\psi}^{-1/p}$, with the convention
$0^{-1/p}=\infty$. When $M_{p,\psi}>0$, the measure $\sigma$ is
optimal in the domination inequality. In particular,
\begin{equation}\label{eq:strict-hilbert}
 \tfrac12\pi_p(I_H)<\pi_{p,\phi}(I_H)<\pi_p(I_H).
\end{equation}
\end{proposition}

\begin{proof}
Identify $H^*$ with $H$ by the Riesz representation theorem.
Invariance under orthogonal or unitary transformations gives
\[
 \int_{S_H}\psi(|\langle x,u\rangle|)^p\,d\sigma(u)=M_{p,\psi}
 \qquad (x\in S_H).
\]
If $M_{p,\psi}>0$, homogeneity therefore gives domination by $\sigma$
with constant $M_{p,\psi}^{-1/p}$. Summing the resulting inequalities
in the $p$th power gives $\pi_{p,\psi}(I_H)\leq M_{p,\psi}^{-1/p}$.

For the converse, suppose that $C$ is admissible in
\eqref{eq:psi-summing} for $I_H$. By Theorem~\ref{thm:usc-pietsch}
applied to $R_\psi$, there is a probability measure $\mu$ on $B_H$
such that
\[
 1\leq C^p\int_{B_H}\psi(|\langle x,y\rangle|)^p\,d\mu(y)
 \qquad (x\in S_H).
\]
Average over $x$ with respect to $\sigma$. By Tonelli's theorem and
invariance,
\begin{align*}
 1 &\leq C^p\int_{B_H}\int_{S_H}
         \psi(|\langle x,y\rangle|)^p\,d\sigma(x)\,d\mu(y)\\
   &= C^p\int_{B_H}\int_{S_H}
         \psi(\|y\|\,|\langle x,e\rangle|)^p\,d\sigma(x)\,d\mu(y)
     \leq C^p M_{p,\psi},
\end{align*}
where the last inequality uses monotonicity. This proves optimality
and rules out a finite $C$ when $M_{p,\psi}=0$.

For $\iota(t)=t$ we have $\pi_{p,\iota}(I_H)=\pi_p(I_H)$.
Both inequalities in \eqref{eq:phi-comparison} are strict on
$(1/2,1)$, where $\phi(t)=1$. The set of $u\in S_H$ for which
$1/2<|\langle u,e\rangle|<1$ is nonempty and open, hence has positive
$\sigma$-measure. Thus
$M_{p,\iota}<M_{p,\phi}<2^p M_{p,\iota}$, which gives
\eqref{eq:strict-hilbert}.
\end{proof}

\begin{example}[Exact constants in two and three dimensions]\label{ex:strict-dyadic}
Let $H=\mathbb R^3$ or $\mathbb C^2$ with the Euclidean norm, and
write $I=I_H$. For every $0<p<\infty$,
\[
\begin{array}{c|cc}
 H & \pi_{p,\phi}(I)^p & \pi_p(I)^p \\ \hline
 \mathbb R^3 & 2-2^{-p} & p+1 \\[2pt]
 \mathbb C^2 & (4-2^{-p})/3 & (p+2)/2
\end{array}
\]
In particular, at $p=2$ we obtain
\begin{align*}
 \pi_{2,\phi}(I_{\mathbb R^3})&=\frac{\sqrt7}{2}<\sqrt3
     =\pi_2(I_{\mathbb R^3}),\\
 \pi_{2,\phi}(I_{\mathbb C^2})&=\frac{\sqrt5}{2}<\sqrt2
     =\pi_2(I_{\mathbb C^2}).
\end{align*}

To see this, choose $e$ to be the first coordinate vector and set
$Z(u)=|\langle u,e\rangle|$. In the real case, the spherical
coordinates
$u=(\cos\theta,\sin\theta\cos\alpha,\sin\theta\sin\alpha)$
give $d\sigma=(4\pi)^{-1}\sin\theta\,d\theta\,d\alpha$.
Thus $\cos\theta$ is uniform on $[-1,1]$ and $Z$ is uniform on $[0,1]$.
In the complex case, write
\[
 u=(e^{i\alpha}\cos\theta,e^{i\beta}\sin\theta),
 \quad 0\leq\theta\leq\pi/2,\quad 0\leq\alpha,\beta<2\pi.
\]
In the real Euclidean metric, the coordinate tangent vectors are
orthogonal and have lengths
$1$, $\cos\theta$ and $\sin\theta$, respectively, in the order
$\theta,\alpha,\beta$. Hence
$d\sigma=(2\pi^2)^{-1}\cos\theta\sin\theta\,d\theta\,d\alpha\,d\beta$,
so $Z^2=\cos^2\theta$ is uniform on $[0,1]$.

Put $d=1$ in the real case and $d=2$ in the complex case. In both
cases $\sigma(N_t(e))=1-t^d$ for $0<t\leq1$. Consequently,
\begin{align*}
 M_{p,\iota}&=d\int_0^1 t^{p+d-1}\,dt=\frac{d}{p+d},\\
 M_{p,\phi}&=(2^p-1)\sum_{k=1}^{\infty}2^{-kp}(1-2^{-kd})
             =\frac{1-2^{-d}}{1-2^{-(p+d)}}.
\end{align*}
Here the second identity follows from \eqref{eq:phi-layer} by summing
two geometric series. Taking reciprocals as in
Proposition~\ref{prop:spherical} gives the stated values.
\end{example}

\section*{Declarations}

\noindent\textbf{Competing interests.} The authors declare that they have no competing interests.

\noindent\textbf{Funding.} N.~G.~Albuquerque, A.~Raposo Jr., and J.~Santos
were partially supported by CNPq through Grants No.~406457/2023-9 and
No.~403964/2024-5. In addition, A.~Raposo Jr.\ was supported by CNPq Grant
No.~302341/2025-0, and J.~Santos was supported by CNPq Grant No.~305655/2025-6.

\noindent\textbf{Data availability.} No data were generated or analyzed in this study.

\noindent\textbf{Code availability.} The Lean source files, verification report,
and compilation log are publicly available on
\href{https://doi.org/10.5281/zenodo.25616417}{Zenodo}~\cite{ASRLean},
together with instructions for checking the proofs with Lean~4.26.0~\cite{Lean4}
and Mathlib~v4.26.0~\cite{Mathlib}.

\section*{Declaration of generative AI and AI-assisted technologies in the manuscript preparation process}

During the preparation of this work, the authors used OpenAI's ChatGPT to assist with language editing, organization, and presentation of the manuscript, including checks of expository consistency and references. ChatGPT also assisted in developing the spherical averaging argument,
computing the examples, and drafting the proof by simultaneous continuous
majorants. ChatGPT generated the Lean code and the accompanying verification
report. The authors take full responsibility for the content of the
manuscript.


\begin{thebibliography}{99}

\bibitem{ASRLean}
N.~G.~Albuquerque, A.~Raposo Jr.\ and J.~Santos,
\emph{A level-set approach to Pietsch domination: Lean formalization},
version~1.0.0 [computer software], Zenodo, 2026.\newline
\url{https://doi.org/10.5281/zenodo.25616417}.

\bibitem{BPR}
G. Botelho, D. Pellegrino and P. Rueda,
A unified Pietsch domination theorem,
\emph{J. Math. Anal. Appl.} \textbf{365} (2010), 269--276.

\bibitem{BPSS}
G. Botelho, D. Pellegrino, J. Santos and J. B. Seoane-Sep\'ulveda,
Abstract extrapolation theorems for absolutely summing nonlinear operators,
\emph{J. Math. Anal. Appl.} \textbf{421} (2015), 730--746.

\bibitem{BotelhoSantos}
G. Botelho and J. Santos,
A Pietsch domination theorem for $(\ell_p^s,\ell_p)$-summing operators,
\emph{Arch. Math. (Basel)} \textbf{104} (2015), 47--52.

\bibitem{CabreraJimenezRuiz}
M. G. Cabrera-Padilla, A. Jim\'enez-Vargas and D. Ruiz-Casternado,
$p$-summing Bloch mappings on the complex unit disc,
\emph{Banach J. Math. Anal.} \textbf{18} (2024), Paper No. 9.

\bibitem{Campos}
J. R. Campos,
An abstract result on Cohen strongly summing operators,
\emph{Linear Algebra Appl.} \textbf{439} (2013), 4047--4055.

\bibitem{Lean4}
L. de Moura and S. Ullrich,
\href{https://doi.org/10.1007/978-3-030-79876-5_37}{The Lean 4 Theorem Prover and Programming Language},
in \emph{Automated Deduction -- CADE 28},
Lecture Notes in Computer Science \textbf{12699},
Springer, Cham, 2021, 625--635.

\bibitem{DJT}
J. Diestel, H. Jarchow and A. Tonge,
\emph{Absolutely Summing Operators},
Cambridge Studies in Advanced Mathematics 43,
Cambridge University Press, Cambridge, 1995.

\bibitem{MastyloSanchez}
M. Masty\l{}o and E. A. S\'anchez P\'erez,
Lipschitz $(q,p)$-summing maps from $C(K)$-spaces to metric spaces,
\emph{J. Geom. Anal.} \textbf{33} (2023), Paper No. 113.

\bibitem{Mathlib}
The mathlib Community,
\href{https://doi.org/10.1145/3372885.3373824}{The Lean Mathematical Library},
in \emph{Proceedings of the 9th ACM SIGPLAN International Conference on
Certified Programs and Proofs} (CPP 2020), ACM, 2020, 367--381.

\bibitem{Pietsch}
A. Pietsch,
\emph{Operator Ideals},
North-Holland Mathematical Library 20,
North-Holland, Amsterdam, 1980.

\bibitem{PSgeneral}
D. Pellegrino and J. Santos,
A general Pietsch domination theorem,
\emph{J. Math. Anal. Appl.} \textbf{375} (2011), 371--374.

\bibitem{PSS}
D. Pellegrino, J. Santos and J. B. Seoane-Sep\'ulveda,
Some techniques on nonlinear analysis and applications,
\emph{Adv. Math.} \textbf{229} (2012), 1235--1265.

\bibitem{Saadi}
K. Saadi,
Some properties for Lipschitz strongly $p$-summing operators,
\emph{J. Math. Anal. Appl.} \textbf{423} (2015), 1410--1426.

\end{thebibliography}
\end{document}